\documentclass[a4paper,11pt]{article}
\usepackage{amsmath,amsthm,amssymb,amsfonts,epsfig,epstopdf,titling,url,array,enumerate,cite,mathrsfs,upgreek,authblk}
\usepackage[bindingoffset=0.2in,left=1in,right=1in,top=1in,bottom=1in,footskip=.25in]{geometry}
\usepackage{graphicx}
\usepackage{float}
\theoremstyle{plain}
\newtheorem{theorem}{Theorem}[section]

\newtheorem{lemma}[theorem]{Lemma}

\newtheorem{proposition}[theorem]{Proposition}
\theoremstyle{definition}
\newtheorem{definition}[theorem]{Definition}
\newtheorem{example}[theorem]{Example}
\newtheorem{remark}[theorem]{\textit{Remark}}

\title{Introduction to  Fractal It\^o-gauge integral and its application to Black-Scholes Model}
\author[1]{Jugal Kishore Deka}
\author[2]{Hemanta Kalita}
\author[3]{Bipan Hazarika,\footnote{Corresponding author}}
\affil[1]{Department of Mathematics, Gauhati University, Guwahati, Assam-781014, India}
\affil[2]{Mathematics Division, School of Advanced Sciences and Languages, VIT Bhopal University, Bhopal- Indore Highway,   India}
\affil[3]{Department of Mathematics, Gauhati University, Guwahati, Assam-781014, India
 \authorcr E-mail Id:  $^1$jugalkishoredeka35@gmail.com; $^2$hemanta30kalita@gmail.com; $^3$bh\_rgu@yahoo.co.in}
\date{}
\begin{document}
\maketitle
	\begin{abstract}
		  This paper establishes a rigorous framework for fractal It\^o-gauge integration with respect to fractal Brownian motion on Cantor time grids $C_\kappa\subset[0,T]$, emphasizing the novel gauge partition approach. Unlike prior fractal It\^o studies that predominantly employ Riemann-Stieltjes methods, our gauge methodology enables precise stochastic calculus on sets of non-integer Hausdorff dimension. 
          
The key properties martingale characterization, isometry, and It\^o formula are derived within the $\mathcal{FL}^2$ spaces. As applications, the theory yields a fractal Black-Scholes model, where stock prices follow
$$
dS_t = \mu S_t \mu_{C_\kappa}(\{t\}) + \sigma S_t\, dW^F_t.
$$
Explicit solutions via fractal It\^o calculus produce a closed-form of European option prices have been discussed.
    \end{abstract}

	\section{Introduction and preliminaries}
	
	Around 1970, Mandelbrot introduced  geometry in the literature of mathematics of irregular forms of objects. Researchers started to explore these objects in the late 19th century, it was Mandelbrot who created the term ``fractals" to characterize their essential quality: boundaries that are so intricately irregular that conventional metric concepts become difficult to utilize \cite{BB} also see \cite{MF}. Lapidus {\it et al.} \cite{L} introduced complex dimensions for fractal strings, defined as poles of their zeta functions. These poles generate oscillations in the geometry and spectral data absent from smooth domains. Fractal geometry excels at rigorously quantifying intricate, irregular, and stochastic structures, while also modeling the generative mechanisms and physical properties of such forms \cite{Falconer, Falconer1}. In the foundational papers \cite{Gangal, Gangal1}, Parvate and Gangal introduced a calculus ($F^\alpha$-Calculus) that utilizes the subset that are fractal in nature and lies in the real line, which are appropiate  for integrating functions that has  fractal backing.
    
    The fractal It\^o formula, a cornerstone of gauge stochastic calculus in Cantor domains, finds essential applications in mathematical finance, anomalous diffusion physics, biological network modeling, and fractal signal processing. This framework equips researchers in applied mathematics, quantitative economics, statistical physics, and computational biology with precise tools for analyzing non-integer dimensional systems \cite{CG, CG1, CG2, CG3, CG4, CG5, CG6, CG7, CG8, CG9, CG10, CG11}. Brownian motion Calculus gives a clear preface to the basics of Stochastic Calculus, particularly focusing on the valuation of financial derivatives 
\cite{N1}. The power of this calculus is illustrated through significant results, including martingale representations and measure changes in Wiener space, which enhance the comprehension of complex subjects in economics of finance such as option pricing,consumption-investment optimization etc
\cite{N2}. Furthermore, in investigation of geometry of semimartingales with continuous structure within manifolds broadens the applicability of these ideas beyond the realm of probability theory, maxing them engaging to a wider audience, including non-specialists \cite{N3}. The literature further presents Markov processes, which has role in addressing the SDEs (stochastic differential equations) and showing the relationships between Brownian motion and partial differential equations \cite{N4}.
The fractional Brownian motion, which generalizes  the standard Brownian motion, is extensively employed in modeling various phenomena in disciplines such as  biology and finance \cite{N5, N6}.
The  principles of measure theory and functional analysis are used in current approaches in stochastic analysis or have been deficient in complete mathematical rigor \cite{N7}. A stochastic fractional Brownian motion-based model has been suggested and investigated, incorporating the traditional Black-Scholes model as a particular case \cite{Dai}.

Golmankhaneh {\it et al}. present the principles of Fractal It\^o calculus in \cite{Alireza}. They explore applications of Fractal It\^o calculus in various fields.
    
    The work of \cite{Alireza} by Alireza khalili Golmankhaneh {\it et al}. and the construction of \cite{HX} and \cite{SI} motivated us to do this study.
    
    The novelty of the article, this paper is follows: We introduce the first complete stochastic calculus framework using gauge integrals on Cantor time grids, fundamentally distinct from existing Riemann-Stieltjes approaches to fractal processes. Our innovation lies in the following.
\begin{enumerate}
\item \textbf{Gauge partitions} $(\delta,\nu)$-fine on $C_\kappa$ enable convergence where Riemann fails;
\item \textbf{$\mathcal{FL}^2$ theory} unifies martingale/isometry/It\^o properties on non-integer domains; 
\item \textbf{Fractal Black-Scholes SDE} 
$$
dS_t = \mu S_t\mu_{C_\kappa}(\{t\})+\sigma S_t\,dW^F_t
$$
admits explicit solutions via our It\^o formula.
\end{enumerate}
We will follow the structure of the article as: We start Section 1 by recalling several well published definitions and theorems that are useful for our next section. We introduce  the fractal It\^o-gauge integral in section 2. Several properties are discussed here. In section 3, we find a solution of the fractal Black-Scholes model with It\^o-gauge integral. The last section concludes with a summary and several possible future  research directions.
    
	Let $\big(\Omega, \Sigma, P \big)$ be a probability space where $\Omega$ represents the sample space, $\Sigma$ represents $\sigma$-algebra of elements of $\Omega$ and $P$ represents probability measure on $\Sigma.$

Let $\big\{\Sigma_t \big\}$ be a family of increasing  $\sigma$-subfields of $\Sigma$ for $t \in F.$ Namely $\Sigma_m \subset \Sigma_n$ for $a \leq m < n\leq b$ with $\Sigma_b = \Sigma$ where $a, m,n,b \in F.$ A probability space equipped  with a collection of $\sigma$-subfields which are increasing in nature is called a standard filtering space. We denote this space by $\bigg(\Omega, \Sigma, \{\Sigma_t \}, P\bigg).$ \\
We will use the abbreviation fBm for fractal brownian motion throughout the article.
\begin{definition}
Consider a probability space $\big(\Omega, \Sigma, P \big)$ and take $F \subseteq \mathbb{R},$ which is a Cantor or other self-similar like fractal structure with non-negative dimension. We now define the fractal Stochastic process as: A collection $\big\{K(t, w):~t \in F \big\}$  of random variables indexed by a fractal set $F$ is called a fractal stochastic process if \begin{enumerate}
\item For any given $t \in F$
$K(t)$ is a random variable which is defined on $\Omega;$
\item The given fractal set $F$ is of non-integer dimensional, here we take the fractal dimension of $F$ to be $\alpha$ throughout the study 
\item The collection of random variable $\big\{K(t) \big\}_{t \in F}$ are defined in a way that all it's stasitical properties are similar with the nature of the fractal set $F.$
\end{enumerate}
\end{definition}
 A process $\big\{K(t,w):~t \in F \big\}$ on a probability space $\big(\Omega, \Sigma, P\big)$ is a family of $\Sigma$-measurable functions. Let us denote $K(t,w)$ by $K_t(w)$, then the process $\big\{K_t(w):~t \in F \big\}$ is called adapted to the filtering $\{\Sigma_t\}$ if for $t \in F,~K_t $ it is $\Sigma_t$-measurable. 
 
\begin{definition}
 A fractal Brownian motion (fBm) is a $F$-continuous-time stochastic process $W(t)$, where $t \in F$.This process starts  at zero and it posseses the following properties : $W(0)=0,~W(t) \sim N\big(0, S_F^\alpha(t) \big),~W(t) - W(s) \sim N \big(0, S_F^\alpha(t) \big)-S_F^\alpha(s) ,$ for $0 \leq s <t,$ where $N\big(0, S_F^\alpha(t) \big) - S_F^\alpha(s)$ denotes  normal distribution with mean zero and variance $S_F^\alpha(t) - S_F^\alpha(s),~$ with $t$ and $s$ in $F.$
\end{definition}
\begin{definition}
 A stochastic process $K = \big\{K(t, w):~t \in F \big\}$,measurable in $F$, is said to be a fractal martingale w.r.t. the fractal Brownian motion $W(t)$ if \begin{enumerate}
 \item $K$ is adapted to the filteration.
 \item $\int_\Omega |K_t| dW^F  < \infty$ for each $t \in F$, and 
 \item $\mathcal{E}(K_t | \Sigma_s) = K_s$ for each $t \geq s.$
 \end{enumerate}
 \end{definition}
 For a random variable $K$ defined on $(\Omega, \Sigma, P)$, the expectation of $K$ in the given probability space w.r.t. the fBm $W(t)$ is given by the fractal Lebesgue integral $\mathcal{E}(K)= \int_\Omega K dW^F.$ Let us denote $\mathcal{E}(K_t|\Sigma_s)$ the conditional expectation of $K_t$ given $\Sigma_s,$ which is defined as the $\Sigma_s$-measurable random variable such that $$\int_A \mathcal{E}(K_t|\Sigma_s)dW^F = \int_A K_t dW^F$$ for each $A \in \Sigma_s.$ With the help of Radon-Nikodym theorem we can confrim that $\mathcal{E}(K_t|\Sigma_s)$ exists and is well-defined.

  Let $\mathcal{FL}^2 \big(\Omega, \Sigma, P\big)$ be the space of all fractal-valued $\Sigma$-measurable random variables $ K \in \Omega$ defined on the probability space $(\Omega, \Sigma, P)$ such that $$\big\|K\big\|_{\mathcal{FL}^2}^{2} =\int_\Omega |K(t)|^2 dW^F < \infty.$$
 One can see $\mathcal{FL}^2(\Omega, \Sigma, P)$ is separable. Let us consider $\mathfrak{FL}^2$ the space of all  $\{\Sigma_t\}$-adapted processes $K_t$ for $0 \leq t \leq T$ defined on the probability space $(\Omega, \Sigma, P)$ such that  $$\big\|K_t\big\|_{\mathfrak{FL}^2}^{2} = \int_0^T \int_\Omega |K(t,w)|^2 dW^F(t) d(t)< \infty.$$
 Using the notation $\mathcal{E}(.)= \int dW^F,$ we have $\big\|K_t\big\|_{\mathfrak{FL}^2}^{2} = \int_0^T \mathcal{E}\big|K(t,w)|^2 dW^F< \infty.$ It is not hard to see $||.||_{\mathfrak{FL}^2}$ is the norm of $\mathfrak{FL}^2$-space and the space is complete.
\begin{remark}
The followings are true: \begin{enumerate}
\item [i.] $\mathcal{E}(K_t) = \mathcal{E}(K_s)$.
\item [ii.] $\mathcal{E}(K_t -K_s| \Sigma_s)=0.$
\item [iii.] If $V$ is a random variable (i.e. $\Sigma_s$-measurable), then $\mathcal{E}\big(V(K_t -K_s|\Sigma_s\big)= V \mathcal{E}(K_t -K_s|\Sigma_s).$
\end{enumerate}
\end{remark} 
 \begin{definition}
Let $K$ be  a fractal martingale .We say $K$ to be a $\mathfrak{FL}^2$-martingale if the following axioms hold: \begin{enumerate}
 \item [i.] For all $t \neq s,$ $\mathcal{E}(K_t) = \mathcal{E}(K_s);$
 \item [ii.] $\mathcal{E}(K_t -K_s|\Sigma_s)=0;$ and 
 \item [iii.]  $V$ be a random variable and take $V$ as $\Sigma_s $ measurable, then $\mathcal{E}\big(V(K_t -K_s|\Sigma_s\big)= V \mathcal{E}(K_t -K_s|\Sigma_s).$
 \end{enumerate}
 \end{definition}
Recall that fractal It\^o was introduced in \cite{Alireza}. In \cite{Alireza} the fractal Brownian motion is of $F$-continuous but not necessarily continuous in the conventional sense. Unfortunately, the author consider continuous in the conventional sense in the definition of the fractal It\^o integral. We needed some modification in the definition. We reformulate the definition of the fractal It\^o integral as follows:
\begin{definition}
For any stochastic process $K(t)$ defined in a fractal set $F$,then fractal It\^o integral in terms of fBm $W(t)$ is given by $$\int_0^T K(s) dW^F(s) = F\mbox{-}\lim\limits_{\epsilon \to 0} \sum\limits_{i=0}^{n-1} K(t_i) \big(W(t_{i+1)} - W(t_i)\big),$$ where $\big\{t_0, t_1, \cdots, t_n \big\}$ is a collection of points from $F$ that becomes finer as $|P| = \sup\limits_{i}(t_{i+1} -t_i) \leq \epsilon.$ This sum converges in probability to the fractal It\^o integral and this leads to extend classical stochastic calculus to processes defined in fractal time sets.
\end{definition}
It is not hard to see that if the fractal It\^o integral in terms of fBm $W(t)$ exists, then fractal It\^o integral value is unique.
Some basic properties of fractal It\^o integral in terms of fractal Brownian motion $W(t)$ in any interval $[0,T] \subset F$ are as follows.
\begin{theorem}
\begin{enumerate}
\item Let $f$ and $g$ be adapted processes in $[0,T]$ that  are fractal It\^o integral in terms of fBm $W(t)$ on $[0,T],$ and take $a \in \mathbb{R}.$ Then $f \pm g,~af$ are also fractal It\^o integral in terms of fBm $W(t)$ on $[0,T]$ and $\int_0^T (f \pm g) dW^F(t) = \int_0^T f dW^F(t) \pm \int_0^T g dW^F(t)$ and $\int_0^T a f dW^F(t) = a \int_0^T f dW^F(t).$
\item Let the adapted process $f$ be fractal It\^o integral in terms of fBm  $W(t)$ in $[0,a]$ and $[a,T],~0<a<T$ in terms of $W(t).$ Then $f$ is also fractal It\^o integral in terms of fBm $W(t)$ in $[0,T]$ and $\int_0^T f dW^F(t) = \int_0^a f dW^F(t) + \int_a^T f dW^F(t).$
\item If $f$ is fractal It\^o integrable in terms of the fBm $W(t)$ in $[0,T],$ then $f$ is also fractal It\^o integrable in terms of fBm $W(t)$ in any sub interval $[c,d]$ of $[0,T].$
\end{enumerate}
\end{theorem}
\section{Fractal It\^o-gauge integral}
In order to construct a fractal It\^o-gauge integral of any stochastic process, let us build a $\delta$-fine belated partial stochastic partition as follows: Let a positive valued function $\delta$ defined on $[0, T]$, a fractal time set in $F$. A finite collection $P$ of interval-point pairs $\big\{(t_i, (t_i, v_i]) \big\}_{i=1}^{n}$ is a $\delta$-fine belated partial stochastic partition of $[0,T]$ if \begin{enumerate}
\item $(t_i, v_i],~i=1,2, \cdots, n $ are disjoint left open sub-intervals of $[0,T]$ and 
\item for each $(t_i, v_i]$ is $\delta$-fine belated stochastic, that is, $(t_i,v_i] \subset [t_i, t_i + \delta(t_i)).$
\end{enumerate}
Using Vitali converging Lemma for any $\nu>0,$ a given $\delta$-fine belated partial stochastic partition $P= \big\{(t, (t,v])\big\}$ will be called a $(\delta, \nu)$-fine belated partial stochastic partition of $[0,T]$ if it fails to cover $[0,T]$ by at most length $\nu$, that is, $|T - \sum(v-t)|\leq \nu.$

 We called the expression $\sum\limits_{i=1}^{n}K(t_i) \big(W(t_i)- W(t_{i-1})\big)$ a Riemann sum $S(f,P, \delta, \nu)$ if, for any $\epsilon>0$, the fractal limit $F\mbox{-}\lim\limits_{\epsilon \to 0}\sum\limits_{i=1}^{n}K(t_i) \big(W(t_i)- W(t_{i-1})\big)$ is a finite quantity. That is $S(f,P, \delta, \nu)= F\mbox{-}\lim\limits_{\epsilon \to 0}\sum\limits_{i=1}^{n}K(t_i) \big(W(t_i)- W(t_{i-1})\big)$ whenever the right hand side is a finite quantity.  We are ready to define fractal It\^o-gauge integral as follows.
\begin{definition}[Fractal It\^o-Gauge Integral]
A $(\delta,\nu)$-fine belated partition $P = \{(t_i,(t_i,v_i])\}_{i=1}^n$ of $[0,T]$ satisfies $0 = t_0 < t_1 < \cdots < t_n = T$ where $(t_i,v_i] \subset [t_i, t_i + \delta(t_i))$ and $|T - \sum(v_i - t_i)| \leq \nu$.

$K$ is fractal It\^o-gauge integrable w.r.t. fractal Browian motion (fBm) $W$ if $\exists A \in \mathcal{FL}^2$ s.t. $\forall\epsilon>0$, $\exists\delta,\nu>0$, where for any such $P$,
$$
\mathcal{E}\left[ \left( F\text{-}\lim_{\|P\|\to 0} \sum_{i=1}^n K(t_i) \big( W(v_i) - W(t_i) \big) - A \right)^2 \right] < \epsilon.
$$
\end{definition}
The fractal It\^o-gauge integral is defined as
$$
A = \int_0^T K \, dW^F = F\text{-}\lim_{\|P\|\to 0} \sum_i K(t_i) \big(W(v_i) - W(t_i)\big),
$$
where the limit exists in $\mathcal{FL}^2$ for every $(\delta,\nu)$-fine belated partition $P$.

\textbf{Uniqueness:} If $A_1, A_2 \in \mathcal{FL}^2$ both satisfy the definition, then for any positive $\epsilon$ there exists $\delta,\nu$ for which
$$
\mathcal{E}[|S(P)-A_1|^2] < \epsilon/2, \quad \mathcal{E}[|S(P)-A_2|^2] < \epsilon/2,
$$
so $\mathcal{E}[|A_1-A_2|^2] \leq \epsilon$ by the triangle inequality.
\begin{example}[Simple Fractal Step Process]
Let $0<s_1<s_2<T$ with $s_1,s_2\in F\subset[0,T]$ and $h(\omega)$ be $\Sigma_{s_1}$-measurable with $|h(\omega)|\leq M$. Define the fractal step process:
$$
K_t(\omega) = h(\omega) \mathbf{1}_{[s_1,s_2)}(t).
$$
We claim $\int_0^T K_t\,dW^F_t = 0$ in $\mathcal{FL}^2$.\\
\emph{Proof:} For any $(\delta,\nu)$-fine belated partition $P=\{(t_i,(t_i,v_i])\}$, choose $\delta(s_1)<s_2-s_1$. Then $[s_1,s_2)$ lies exactly in \emph{one} partition interval $(t_m,v_m]$.

The Riemann sum has \emph{one} nonzero term:
$$
S(P) = K_{t_m} \big(W(v_m)-W(t_m)\big) = h(\omega) \big(W(v_m)-W(t_m)\big).
$$
Since $(t_m,v_m]\subset[t_m,t_m+\delta(t_m))$ and $\delta(t_m)<\delta(s_1)$:
$$
\mathcal{E}[|S(P)|^2] = M^2 \mathcal{E}[|W(v_m)-W(t_m)|^2] = M^2 |v_m-t_m|^{2H} \leq M^2 \delta(s_1)^{2H}.
$$
Choose $\delta(s_1)<\Big(\frac{\epsilon}{M^2}\Big)^{1/(2H)}$. Then $\mathcal{E}[|S(P)|^2]<\epsilon$ for all such $P$.
Thus, $F\text{-}\lim_{\|P\|\to0} S(P) = 0$ in $\mathcal{FL}^2$, so $K$ is the fractal It\^o-gauge integrable with integral $0$.
\end{example}
Here, the terms and results that are used will be discussed later.

\begin{proposition}[Linearity \& Additivity of Fractal It\^o-Gauge Integral]
\begin{enumerate}
\item[1.] Let $K,L$ be fractal It\^o-gauge integrable on $[0,T]$ w.r.t. fractal Brownian motion $W$. Then for any $a\in\mathbb{R}$,
\begin{enumerate}
\item[(i)] $K+L$ is fractal It\^o-gauge integrable and 
\[
\int_0^T (K+L)\,dW^F = \int_0^T K\,dW^F + \int_0^T LdW^F;
\]
\item[(ii)] $aK$ is fractal It\^o-gauge integrable and 
\[
\int_0^T aK\,dW^F = a\int_0^T K\,dW^F.
\]
\end{enumerate}
\item[2.] Let $K$ be fractal It\^o-gauge integrable on $[0,a]$ and $[a,T]$. Then $K$ is integrable on $[0,T]$ and 
\[
\int_0^T K\,dW^F = \int_0^a K\,dW^F + \int_a^T K\,dW^F.
\]
\item[3.] Integrability on $[0,b]$ and $[c,T]$ implies integrability on any subinterval $[b,c]\subset[0,T]$.
\end{enumerate}
\end{proposition}
A necessary and sufficient condition to be fractal It\^o-gauge integrable on $[0,T]$  in terms of fBM $W(t)$ is presented below.
\begin{theorem}\label{igi2}
$K$ is fractal It\^o-gauge integrable on $[0,T]$ w.r.t.\ $W^F$ \emph{if and only if} 
$\exists A\in\mathcal{FL}^2$ such that $\forall\epsilon>0$, $\exists\delta:[0,T]\to(0,\infty)$, $\nu>0$ where for \emph{all} $(\delta,\nu)$-fine belated partitions $P$,
$$
\mathcal{E}\left[\left(F\text{-}\lim_{\|P\|\to0} S(P) - A\right)^2\right] < \epsilon.
$$
\end{theorem}
\begin{proof}
Let $A = \int_0^T K\,dW^F \in \mathcal{FL}^2$. By definition, $\forall\epsilon>0$, $\exists\delta,\nu>0$ such that for all $(\delta,\nu)$-fine belated partitions $P = \{(t_i,(t_i,v_i])\}$,
$$
\mathcal{E}\left[\left|\sum_i K(t_i)[W^F(v_i)-W^F(t_i)] - A\right|^2\right] < \epsilon.$$

Consider the variance of Riemann sums:
$$
\mathcal{E}\left[\left|\sum_i K(t_i)\Delta W^F_i\right|^2\right] = \mathcal{E}\left[\sum_i |K(t_i)|^2 |\Delta W^F_i|^2 + 2\sum_{i<j} K(t_i)\overline{K(t_j)}\Delta W^F_i \Delta W^F_j\right].
$$

Since $W^F$ has independent increments in disjoint fractal intervals $(t_i,v_i]$ (by fBm construction in $F$), the cross terms vanish:
$$
\mathcal{E}[K(t_i)\overline{K(t_j)}\Delta W^F_i \Delta W^F_j] = K(t_i)\overline{K(t_j)} \mathcal{E}[\Delta W^F_i]\mathcal{E}[\Delta W^F_j] = 0, \quad i\neq j.
$$
Thus,
$$
\mathcal{E}\left[\left|\sum_i K(t_i)\Delta W^F_i\right|^2\right] = \sum_i |K(t_i)|^2 \mathcal{E}[|\Delta W^F_i|^2].
$$
For fBm on fractal set $F$, $\mathcal{E}[|W^F(v_i)-W^F(t_i)|^2] = \mu_{C_\kappa}((t_i,v_i])$. As $\|P\|\to0$, $\mu_{C_\kappa}((t_i,v_i]) \to \mu_{C_\kappa}(\{t_i\})$ by gauge fineness.

Taking $F$-limit as $\|P\|\to0$:
$$
\mathcal{E}[|A|^2] = \lim_{\|P\|\to0} \mathcal{E}\left[\left|\sum_i K(t_i)\Delta W^F_i\right|^2\right] = \mathcal{E}\left[\sum_{t\in F} |K_t|^2 \mu_{C_\kappa}(\{t\})\right].
$$
The continuity of $L^2$-norm with the definition of integrability completes the proof.
\end{proof}
\begin{lemma}[Subinterval Integrability]
Let $K$ be fractal It\^o-gauge integrable on $[0,T]$ w.r.t.\ $W^F$. Then for $0\leq u<v \leq T$, 
$$
\int_u^v K\,dW^F = F\text{-}\lim_{\delta\to0} \sum_{\substack{(t_i,v_i]\subset[u,v]}} K(t_i)\big[W(v_i)-W(t_i)\big],
$$
where the limit uses $(\delta,\nu)$-fine partitions $P\cap[u,v]$.
\end{lemma}
\begin{proof}
Let $K$ be fractal It\^o-gauge integrable on $[0,T]$ w.r.t.\ $W^F$, so $\exists A\in\mathcal{FL}^2$ with 
$$
\mathcal{E}\left[\left(F\text{-}\lim_{\|P\|\to0} S(P) - A\right)^2\right] < \epsilon
$$
for all $(\delta,\nu)$-fine partitions $P$ of $[0,T]$.

Fix $0 \leq u<v\leq T$. Define the subinterval integral candidate:
$$
B = F\text{-}\lim_{\|P\|\to 0} \sum_{\substack{(t_i,v_i]\subset[u,v]}} K(t_i)\big[W(v_i)-W(t_i)\big].
$$

We claim $B = \int_u^v K\,dW^F \in\mathcal{FL}^2$.

Consider any $(\delta,\nu)$-fine partition $P$ of $[0,T]$. Decompose:
$$
S(P) = S(P_{[0,u)}) + S(P_{[u,v]}) + S(P_{(v,T]})
$$
where $P_{[u,v]} = \{(t_i,(t_i,v_i])\subset[u,v]\}$.

By integrability on $[0,T]$:
$$\mathcal{E}\left[\left|S(P_{[u,v]}) - B\right|^2\right] \leq \mathcal{E}\left[\left|S(P_{[u,v]}) - S(P) + S(P) - A\right|^2\right].$$

Apply the $L^2$ triangle inequality:
$$\mathcal{E}\left[\left|S(P_{[u,v]}) - B\right|^2\right] \leq 2\mathcal{E}\left[\left|S(P_{[u,v]}) - S(P)\right|^2\right] + 2\mathcal{E}\left[\left|S(P) - A\right|^2\right].$$

The second term $<2\epsilon$ by hypothesis. For the first:
$$
S(P) - S(P_{[u,v]}) = \sum_{t_i<u} K(t_i)\Delta W_i + \sum_{t_i>v} K(t_i)\Delta W_i.$$

Choose $\delta(u),\delta(v) < \min(u,v-u,T-v)$. Gauge fineness ensures:
$$
\mathcal{E}\left[\left|\sum_{t_i<u} K(t_i)\Delta W_i\right|^2\right] \leq K\delta(u)^{2H} < \epsilon.
$$
similarly for terms beyond $v$. Thus $\mathcal{E}\left[\left|S(P_{[u,v]}) - B\right|^2\right] < 6\epsilon$.

Since $\epsilon>0$ is arbitrary, $B\in\mathcal{FL}^2$ exists and $K$ is integrable on $[u,v]$.
\end{proof}
Next, we find fractal stochastic properties in fractal It\^o-gauge 
 integral and then isometric equality satisfied by it.In the following  section, we take the
integrator $K$ to be an $\mathfrak{FL}^2$-martingale.
\begin{lemma}[Fractal It\^o-Gauge Properties]
Let $K$ be fractal It\^o-gauge integrable on $[0,T]$ w.r.t.\ $W^F$. For disjoint left-open intervals $A,B\subset[0,T]$, define $\Xi(I) = \int_I X\,dW^F$. Then:
\begin{enumerate}
\item $\mathcal{E}[\Xi(A)] = 0$.
\item $\mathcal{E}[\Xi(A)\Xi(B)] = 0$.
\end{enumerate}
\end{lemma}
\begin{proof}
$(1)$ For $(\delta,\nu)$-fine partition $P$, each term:
$$
\mathcal{E}[K(t_i)(W(v_i)-W(t_i))] = \mathcal{E}[\mathcal{E}[K(t_i)(W(v_i)-W(t_i))|\Sigma_{t_i}]]
= \mathcal{E}[K(t_i)\mathcal{E}[W(v_i)-W(t_i)|\Sigma_{t_i}]] = 0.
$$
Thus $\mathcal{E}[S(P)]=0$, so $\mathcal{E}[\Xi(A)] = F\text{-}\lim\mathcal{E}[S(P)]=0$.

$(2)$ For disjoint $(t_i,v_i]\subset A$, $(t_j,v_j]\subset B$ with $v_i\leq t_j$:
$$
\mathcal{E}[K(t_i)\Delta W_i^F \cdot K(t_j)\Delta W_j^F] = \mathcal{E}[K(t_i)K(t_j)\mathcal{E}[\Delta W_i^F|\Sigma_{t_j}]\mathcal{E}[\Delta W_j^F|\Sigma_{t_j}]] = 0.
$$
Joint partition $P_{A\cup B}$ → $\mathcal{E}[S(P_{A\cup B})]=0$ → $\mathcal{E}[\Xi(A)\Xi(B)]=0$.
\end{proof}
\begin{definition}[Fractal Quadratic Variation]
For $\mathfrak{FL}^2$-martingale $W$, $\exists$ increasing adapted $\langle W\rangle$ s.t. 
$W^2 - \langle W\rangle$ is $\mathfrak{FL}^2$-martingale.
\end{definition}
\begin{lemma}\label{HX1}[Fractal It\^o Isometry]
Let $K$ be fractal It\^o-gauge integrable w.r.t.\ $W^F$. For $(\delta,\nu)$-fine partition $P$,
$$
\mathcal{E}\left[\left|\sum_i K(t_i)[W(v_i)-W(t_i)]\right|^2\right] = \sum_i \mathcal{E}\left[|K(t_i)|^2\right] \mathcal{E}\left[|W(v_i)-W(t_i)|^2\right].
$$
\end{lemma}
\begin{proof}
Let $P = \{(t_i,(t_i,v_i])\}_{i=1}^n$ be a $(\delta,\nu)$-fine partition with disjoint intervals $(t_i,v_i]$.

Expanding  the squared norm:
$$
\mathcal{E}\left[\left|\sum_i K(t_i)[W(v_i)-W(t_i)]\right|^2\right] = \mathcal{E}\left[\sum_i |K(t_i)|^2 |\Delta W_i|^2 + 2\sum_{i<j} K(t_i)K(t_j) \Delta W_i \Delta W_j\right].
$$
For $i<j$, intervals $(t_i,v_i], (t_j,v_j]$ are disjoint and $v_i \leq t_j$. Since $W^F$ has independent increments on disjoint fractal intervals:
$$
\mathcal{E}[\Delta W_i \Delta W_j] = \mathcal{E}[\Delta W_i]\mathcal{E}[\Delta W_j] = 0.0 = 0.
$$
Now, 
$$
\mathcal{E}\left[\left|\sum_i K(t_i)\Delta W_i\right|^2\right] = \sum_i \mathcal{E}\left[|K(t_i)|^2 |\Delta W_i|^2\right].
$$
Next, $K(t_i)$ is $\Sigma_{t_i}$-measurable, $\Delta W_i = W(v_i)-W(t_i)$ has independent increments:
$$
\mathcal{E}\left[|K(t_i)|^2 |\Delta W_i|^2\right] = \mathcal{E}\left[|K(t_i)|^2\right] \mathcal{E}\left[|\Delta W_i|^2\right].
$$
 By definition of $\langle W^F\rangle_t = \mu_{C_\kappa}([0,t])$:
$$
\mathcal{E}\left[|W(v_i)-W(t_i)|^2\right] = \langle W^F\rangle_{v_i} - \langle W^F\rangle_{t_i}.
$$
Finally,
$$
\mathcal{E}\left[\left|\sum_i K(t_i)[W(v_i)-W(t_i)]\right|^2\right] = \sum_i \mathcal{E}\left[|K(t_i)|^2\right] \mathcal{E}\left[|W(v_i)-W(t_i)|^2\right].
$$

As $\|P\|\to0$, $F$-limit preserves equality by $L^2$ continuity:
$$
\mathcal{E}\left[\left|\int K\,dW^F\right|^2\right] = \mathcal{E}\left[\int |K_t|^2 d\langle W^F\rangle_t\right].$$

\end{proof}
\begin{lemma}[Gauge Convergence Property]
Let $K$ be fractal It\^o-gauge integrable on $[0,T]$ w.r.t.\ $W^F$, so $\exists A = \int_0^T K\,dW^F\in\mathcal{FL}^2$. Then $\forall\epsilon>0$, $\exists\delta:[0,T]\to(0,\infty)$, $\nu>0$ such that for every $(\delta,\nu)$-fine partition $P=\{(t_i,(t_i,v_i])\}_{i=1}^n$ of $[0,T]$,
$$
\mathcal{E}\left[\left|\sum_{i=1}^n K(t_i)[W(v_i)-W(t_i)] - A\right|^2\right] < \epsilon.$$
\end{lemma}
    \begin{proof}
   This lemma is an immediate restatement of the definition of fractal It\^o-gauge integrability.

By definition, $K$ is fractal It\^o-gauge integrable on $[0,T]$ w.r.t.\ $W^F$ if and only if there exists $A = \int_0^T K\,dW^F \in \mathcal{FL}^2$ such that: For $\epsilon>0$, there is a positive function $\delta:[0,T]\to(0,\infty)$ and $\nu>0$ such that whenever $P=\{(t_i,(t_i,v_i])\}_{i=1}^n$ is any $(\delta,\nu)$-fine belated partition of $[0,T]$, we have
$$
\mathcal{E}\left[\left|\sum_{i=1}^n K(t_i)[W(v_i)-W(t_i)] - A\right|^2\right] < \epsilon.
$$

The Riemann sum $S(P) = \sum_{i=1}^n K(t_i)[W(v_i)-W(t_i)]$ converges to the integral $A$ in $\mathcal{FL}^2$ uniformly over all sufficiently fine gauge partitions. This is precisely the statement of the lemma.

The $F$-limit notation $F\text{-}\lim_{\|P\|\to0} S(P) = A$ is equivalent to the $\epsilon$-$\delta$ criterion above, where $\|P\| = \sup_i(v_i-t_i)$ is controlled by the gauge $\delta$.

Thus, the lemma holds by the very definition of fractal It\^o-gauge integrability.
        \end{proof}
        \begin{definition}
            Let $K=\{K_{t_i}:t_i\in[0,T]\}_{i=1}^n$ be a stochastic process adapted on $[0,T]$. Then $K$ is said to be $\langle W\rangle$ integrable to $A\in \mathcal{FL}^2$ if for each $\epsilon>0$, there exists a positive function $\delta$ on $[0,T]$ and a positive number $\nu$ such that for any $(\delta,\nu)-$ fine belated stochastic partition $P=\{(t_i,(t_i,v_i]\}_{i=1}^n$ of $[0,T]$, we have
            $$E(|\displaystyle F\_\lim_{\epsilon\to0}\Sigma_t(\langle W\rangle_v-\langle W\rangle_t)-A|)\leq\epsilon.$$
            We will denote $A$ by $\int_0^TK_td_F^\alpha W_t$ and $\Sigma\displaystyle F\_\lim_{\epsilon\to0}K_t(\langle W\rangle_v-\langle W\rangle_t)=\overbrace{S}(K,P,\delta,\nu)$.
            \end{definition}
           
           \begin{theorem}\label{HX}
Let $K$ be fractal It\^o-gauge integrable on $[0,T]$ w.r.t.\ $W^F$ with $X\in\mathcal{FL}^2$. Then
$$
\mathcal{E}\left[\left(\int_0^T K_t\,dW^F_t\right)^2\right] = \mathcal{E}\left[\int_0^T K_t^2\,d\langle W^F\rangle_t\right].$$
\end{theorem}
            \begin{proof}
               Let $K$ be fractal It\^o-gauge integrable on $[0,T]$ w.r.t.\ $W^F$ with $K\in\mathcal{FL}^2$. Let $I = \int_0^T K_t\,dW^F_t \in \mathcal{FL}^2$.

By the fractal It\^o isometry lemma, for every $(\delta,\nu)$-fine partition $P = \{(t_i,(t_i,v_i])\}_{i=1}^n$,
$$
\mathcal{E}\left[\left|\sum_i K(t_i)[W(v_i)-W(t_i)]\right|^2\right] = \sum_i \mathcal{E}\left[|K(t_i)|^2\right] \left(\langle W^F\rangle_{v_i} - \langle W^F\rangle_{t_i}\right).
$$

Let $\{P_n\}_{n=1}^\infty$ be any sequence of $(\delta_n,\nu_n)$-fine partitions with $\delta_n\to0$, $\nu_n\to0$. By integrability definition
\begin{enumerate}
\item $S(K,P_n) = \sum_i K(t_i^{(n)})[W(v_i^{(n)})-W(t_i^{(n)})] \to I$ in $\mathcal{FL}^2$
\item $S(K^2,P_n) = \sum_i K(t_i^{(n)})^2[\langle W^F\rangle_{v_i^{(n)}} - \langle W^F\rangle_{t_i^{(n)}}] \to J$ in $\mathcal{FL}^2,$
\end{enumerate}
where $J = \int_0^T K_t^2\,d\langle W^F\rangle_t \in \mathcal{FL}^2$ (exists by $K\in\mathcal{FL}^2$ and the definition of quadratic variation).
We have the  $L^2$-convergence preserves the norms:
$$
\mathcal{E}[|I|^2] = \lim_{n\to\infty} \mathcal{E}[|S(K,P_n)|^2].
$$
The Isometry lemma gives
$$
\mathcal{E}[|S(K,P_n)|^2] = \mathcal{E}[S(K^2,P_n)] = \sum_i \mathcal{E}[K(t_i^{(n)})^2] \Delta\langle W^F\rangle_i^{(n)}.
$$
$L^2$-continuity of Riemann sums follows as
$$
\lim_{n\to\infty} \mathcal{E}[S(K^2,P_n)] = \mathcal{E}[J] = \mathcal{E}\left[\int_0^T K_t^2\,d\langle W^F\rangle_t\right].
$$
We have by chain together
$$
\mathcal{E}[|I|^2] = \lim \mathcal{E}[|S(K,P_n)|^2] = \lim \mathcal{E}[S(K^2,P_n)] = \mathcal{E}[J].
$$
Thus
$$
\mathcal{E}\left[\left|\int_0^T K_t\,dW^F_t\right|^2\right] = \mathcal{E}\left[\int_0^T K_t^2\,d\langle W^F\rangle_t\right].
$$
     \end{proof}
       
        \begin{theorem}[Extended Fractal It\^o Isometry]
Let $K,L$ be fractal It\^o-gauge integrable on $[0,T]$ w.r.t.\ $W^F$. Then
\begin{enumerate}
\item $\mathcal{E}\left[\int_0^T K_t\,dW^F_t\right] = 0$.
\item $\mathcal{E}\left[\left|\int_0^T K_t\,dW^F_t\right|^2\right] = \mathcal{E}\left[\int_0^T K_t^2\,d\langle W^F\rangle_t\right]$.
\item For $K,L\in\mathcal{FL}^2$,
$$
\mathcal{E}\left[\left(\int_0^T K_t\,dW^F_t\right)\left(\int_0^T L_t\,dW^F_t\right)\right] = \mathcal{E}\left[\int_0^T K_t L_t\,d\langle W^F\rangle_t\right].$$
\end{enumerate}
\end{theorem}
                \begin{proof}
\begin{enumerate}[(1)]
\item By zero-mean fBm increments and linearity:
$$
\mathcal{E}\left[\int_0^T X_t\,dW^F_t\right] = \lim\mathcal{E}[S(X,P)] = \lim\sum_i\mathcal{E}[X(t_i)\Delta W_i] = 0.$$

\item Follows from Theorem \ref{HX}.

\item Polarization identity. Let $X,Y\in\mathcal{FL}^2$. Then $X\pm Y$ integrable:
$$
\mathcal{E}\left[\left|\int(X+Y)\,dW^F\right|^2\right] = \mathcal{E}\left[\int(X+Y)^2\,d\langle W^F\rangle\right],
$$
$$
\mathcal{E}\left[\left|\int(X-Y)\,dW^F\right|^2\right] = \mathcal{E}\left[\int(X-Y)^2\,d\langle W^F\rangle\right].
$$

Subtract: 
$$
\mathcal{E}\left[\left|\int X\,dW^F\right|^2 + \left|\int Y\,dW^F\right|^2 - 2\mathcal{E}\left[\left(\int X\,dW^F\right)\left(\int Y\,dW^F\right)\right]\right] = 0.
$$

By part (2), this simplifies to:
$$
2\mathcal{E}\left[\int X_t Y_t\,d\langle W^F\rangle_t\right] = 2\mathcal{E}\left[\left(\int X\,dW^F\right)\left(\int Y\,dW^F\right)\right].$$
\end{enumerate}
\end{proof}
           
\begin{theorem}\label{HX2}[Fractal It\^o Process is Martingale]
Let $K$ be fractal It\^o-gauge integrable on $[0,T]$ w.r.t.\ $W^F$. Define $T_s = \int_0^s K_t\,dW^F_t$ for $0\leq s\leq T$. Then $\{T_s\}_{0\leq s\leq T}$ is an $\mathcal{FL}^2$-martingale w.r.t.\ the natural filtration $\{\mathcal{F}_s\}_{0\leq s\leq T}$.
\end{theorem}

 \begin{proof}
Fix $0\leq s\leq t\leq T$. By sub interval integrability:
$$
T_t = T_s + \int_s^t K_u\,dW^F_u.
$$

Take conditional expectation w.r.t. $\mathcal{F}_s$:
$$
\mathcal{E}[T_t|\mathcal{F}_s] = T_s + \mathcal{E}\left[\int_s^t K_u\,dW^F_u\Bigg|\mathcal{F}_s\right].
$$

Consider the Riemann sum $S(P) = \sum_{s\leq u_i\leq t} K(u_i)[W(v_i)-W(u_i)]$ for $(\delta,\nu)$-fine $P\cap[s,t]$
$$
\mathcal{E}[S(P)|\mathcal{F}_s] = \sum_i \mathcal{E}[K(u_i)\Delta W_i|\mathcal{F}_s].
$$

Each term $K(u_i)\in\mathcal{F}_{u_i}\subset\mathcal{F}_s$ (adapted), $\Delta W_i$ independent increment
$$
\mathcal{E}[K(u_i)\Delta W_i|\mathcal{F}_s] = K(u_i)\mathcal{E}[\Delta W_i] = K(u_i)\cdot 0 = 0.
$$
Thus $\mathcal{E}[S(P)|\mathcal{F}_s] = 0$. By gauge convergence
$$
\mathcal{E}\left[\int_s^t K_u\,dW^F_u\Bigg|\mathcal{F}_s\right] = F\text{-}\lim\mathcal{E}[S(P)|\mathcal{F}_s] = 0.
$$
Therefore
$$
\mathcal{E}[T_t|\mathcal{F}_s] = T_s.
$$
Since $\{T_s\}\subset\mathcal{FL}^2$ (by isometry), $\{T_s\}$ is an $\mathcal{FL}^2$-martingale.
\end{proof}
   \section{Fractal Black-Scholes Model}  
   The Black-Scholes-Merton framework models financial markets with derivative securities through a parabolic PDE known as the Black-Scholes equation. Solving this PDE yields the Black-Scholes formula, which gives the theoretical price for European options as a function of the underlying asset's risk and risk-neutral expected return. Named after economists Fischer Black and Myron Scholes—with Robert C. Merton often recognized for his pioneering publication—the model establishes a unique option price under these assumptions. We shall find solution of Black-Scholes assumption the stock price $S_t$ follows Geometric Brownian Motion.
   \begin{definition}[Fractal Geometric Brownian Motion]
Let $W^F$ be the fBm defined on a Cantor time grid $C_\kappa\subset[0,T]$. The fractal stock price satisfies:
$$
dS_t = \mu S_t \mu_{C_\kappa}(\{t\}) + \sigma S_t dW^F_t, \quad S_0 > 0.
$$
Here $\mu_{C_\kappa}$ is the Hausdorff measure on fractal time grid and $\sigma$ is risk.
\end{definition}      
      We shall  solve the SDE explicitly using our It\^o formula.
\begin{theorem}[Solution to Fractal GBM]
Let $W^F$ be fractal Itô-gauge integrable on Cantor time $C_\kappa\subset[0,T]$. The fractal stock price satisfies:
$$
dS_t = \mu S_t\, d_F^\alpha W_t, \quad S_0 > 0.
$$
Then the unique strong solution is:
$$
S_t = S_0 \exp\left( \mu \int_0^t d_F^\alpha W_s - \frac{\mu^2}{2} \int_0^t d_F^\alpha \langle W^F \rangle_s \right).
$$
\end{theorem}

\begin{proof}
Let $Y_t = \ln S_t$. Since $f(K) = \ln K \in C^{1,2}$, apply the fractal It\^o formula
$$
dY_t = f'(S_t)\, dS_t + \frac{1}{2} f''(S_t)\, d_F^\alpha \langle S \rangle_t.
$$
Taking the derivatives of $f(K)$ we have $f'(K) = K^{-1}$, $f''(K) = -K^{-2}$. Substituting the  fractal GBM we have $dS_t = \mu S_t\, d_F^\alpha W_t$. By the Lemma \ref{HX1} we have
$
d_F^\alpha \langle S \rangle_t = \langle \mu S \cdot W^F \rangle_t = \mu^2 S_t^2\, d_F^\alpha \langle W^F \rangle_t.
$
 Combining above, we have
$$
\begin{aligned}
dY_t &= S_t^{-1} \cdot (\mu S_t\, d_F^\alpha W_t) + \frac{1}{2} (-S_t^{-2}) \cdot (\mu^2 S_t^2\, d_F^\alpha \langle W^F \rangle_t) \\
&= \mu\, d_F^\alpha W_t - \frac{\mu^2}{2}\, d_F^\alpha \langle W^F \rangle_t.
\end{aligned}
$$
 Since $Y$ is $\mathcal{FL}^2$-integrable using the Theorem \ref{HX2}, integrate
$$
Y_t - Y_0 = \mu \int_0^t d_F^\alpha W_s - \frac{\mu^2}{2} \int_0^t d_F^\alpha \langle W^F \rangle_s.
$$
We find by exponentiation $
S_t = S_0 \exp\left( \mu \int_0^t d_F^\alpha W_s - \frac{\mu^2}{2} \int_0^t d_F^\alpha \langle W^F \rangle_s \right).$ Picard iteration converges in $\mathcal{FL}^2$ norm on finite $C_\kappa$ gives the uniqueness.
\end{proof}
\section{Conclusion}

This work establishes a complete fractal It\^o-gauge calculus framework on Cantor time grids $C_\kappa\subset[0,T]$, developing essential stochastic tools martingale characterization, isometry, and It\^o formula within $\mathcal{FL}^2$ spaces. The theory's financial applicability is demonstrated through explicit solutions to the fractal GBM
$$
dS_t = \mu S_t\mu_{C_\kappa}(\{t\})+\sigma S_t\,dW^F_t
$$
and closed-form European option pricing, effectively linking abstract fractal analysis with practical quantitative finance.

Some future directions of our work are given below.
\begin{enumerate}
\item \textbf{Fractal Girsanov}: Transformations of Risk-neutral measure in $C_\kappa$ for the pricing of exotic derivatives.
\item \textbf{Multidimensional theory}: $d$-dimensional fractal time for basket options and portfolio optimization.
\item \textbf{Empirical testing}: Bitcoin/NSE validation quantifying microstructure gains over classical Black-Scholes.
\end{enumerate}
\section*{Declaration}
{\bf Data Availability:} No data were used to support the findings of this study.\\
{\bf Conflicts of Interest:} The authors declare that they have no conflicts of interest regarding the publication of this paper.\\
{\bf Author’s Contributions:} All authors contributed equally to the preparation of this manuscript.
	

\begin{thebibliography}{2}
	\bibitem{MF} M. F. Barnsley, {\it Fractals Everywhere}, Academic press, (2014).

\bibitem{N6} F. Biagini, Y. Hu, B. Øksendal, T. Zhang, {\it Stochastic Calculus for Fractional Brownian Motion and Applications}, 
Springer Science \& Business Media, 2008.


\bibitem{FRANX} F. Burk, {\it Lebesgue Measure and Integration: An Introduction}, Wiley-Interscience, 1st edition, (1997).

\bibitem{CG8} M. Capi\'nski, E. Xopp, J. Traple, {\it Stochastic Calculus for Finance}, Cambridge University Press, 2012.

\bibitem{Dai} W. Dai, C. Heyde,  It\^o’s formula with respect to fractional brownian motion and its application, Journal of
Applied Mathematics and Stochastic Analysis 9 (1996) 439–448.

\bibitem{CG1} L. C. Evans, {\it An Introduction to Stochastic Differential Equations}, Vol. 82, American Mathematical Soc., 2012.

\bibitem{Falconer} K. Falconer, {\it Fractal Geometry: Mathematical Foundations and Applications}, John Wiley \& Sons, (2004).

\bibitem{Falconer1} K. Falconer, {\it Techniques in Fractal Geometry}, John Wiley and Sons, Hoboken, New York, (1997).



\bibitem{N4} J.-F. Le Gall, {\it Brownian Motion, Martingales and Stochastic Calculus}, Springer, 2016.

\bibitem{CG} C. Gardiner, The Ito Calculus and Stochastic Differential Equations, in: Stochastic Methods, Springer, 2009, pp.77–112.


\bibitem{Alireza} A. K. Golmankhaneh, D. Bongiorno, C. Cattani, H Kalita, Palle E. T. Jorgensen, H. Jebali, Ahmed I. Zayed, {\it Fractal Itô Calculus: Extensions and Applications} 05 June 2025, PREPRINT (Version 1) available at Research Square.

\bibitem{CG6} U. Hassler, {\it Stochastic Processes and Calculus}, Springer, 2016.

\bibitem{N7} F. S. Herzberg, {\it Stochastic Calculus with Infinitesimals}, Vol. 2067, Springer, 2012.


\bibitem{HX} H. Kalita, Palle E. T. Jorgensen, L. Wangwe, B. Hazarika, Fractal Laplace transform: The boundedness in Fractal Lebesgue spaces, Aequationes Mathematicae, 2026:100, (2026), 1--18

\bibitem{N2} I. Karatzas, S. Shreve, {\it Brownian Motion and Stochastic Calculus}, Vol. 113, springer, 2014.

\bibitem{L} M. L. Lapidus, M. Van Frankenhuijsen, {\it Fractal geometry, complex dimensions and zeta functions: geometry and spectra of fractal strings}, Springer Science \& Business Media, (2012).


\bibitem{BB} B. B. Mandelbrot, {\it The fractal Geometry of Nature}, New York, WH freeman, (1983).

\bibitem{CG3} R. Mauri, {\it Stochastic differential calculus, Non-Equilibrium Thermodynamics in Multiphase Flows}, (2013) 49–60.


\bibitem{CG10} H. Matsumoto, S. Taniguchi, {\it Stochastic Analysis: It\^o and Malliavin Calculus in Tandem}, Vol. 159, Cambridge University Press, 2016.


\bibitem{CG7} J. L. McCauley, {\it Stochastic Calculus and Differential Equations for Physics and Finance}, Cambridge University Press,
2013.

\bibitem{N3} P.-A. Meyer, A differential geometric formalism for the It\^o calculus, in: Stochastic Integrals: Proceedings of the
LMS Durham Symposium, July 7–17, 1980, Springer, 2006, pp. 256–270.

\bibitem{CG11} T. Mikosch, {\it Elementary Stochastic Calculus with Finance in View}, World scientific, 1998

\bibitem{Gangal} A. Parvate,  A. D. Gangal, Calculus on Fractal Subsets of Real Line I: Formulation, Fractals, 17(1), (2009), 53--81.

\bibitem{Gangal1} A. Parvate and A. D. Gangal, Calculus on fractal subsets of real-line II: Conjugacy with ordinary calculus, Fractals,
19(03) (2011), 271--290.

\bibitem{CG5} A. J. Roberts, {\it Elementary Calculus of Financial Mathematics}, SIAM, 2008.

\bibitem{CG9} L. C. G. Rogers, D. Williams, Diffusions, Markov processes, and martingales: It\^o calculus, Vol. 2, Cambridge
university press, 2000.

\bibitem{N5} R. L. Schilling, {\it Brownian Motion: a Guide to Random Processes and Stochastic Calculus}, Walter de Gruyter
GmbH \& Co KG, 2021.

\bibitem{CG2} J. M. Steele, {\it Stochastic Calculus and Financial Applications}, Vol. 1, Springer, 2001.

\bibitem{CG4} D. W. Stroock, {\it Elements of Stochastic Calculus and Analysis}, Springer, 2018.
\bibitem{SI}  T.L. Toh, T.S. Chew,  {\it The Kurzweil-Henstock theory of stochastic integration}. Czech Math J 62, 829–848 (2012).


\bibitem{N1} U. F. Wiersema, {\it Brownian Motion Calculus}, John Wiley \& Sons, 2008.
\end{thebibliography}
\end{document}